\documentclass[11pt,reqno]{amsart}
\usepackage[T1]{fontenc}
\usepackage[utf8]{inputenc}
\usepackage{fullpage}

 \newif\ifHideFoot
\HideFoottrue 

\ifHideFoot
\else
\usepackage[notref,notcite]{showkeys}
\fi 

\usepackage{amssymb,amsmath,amsthm,amscd,mathrsfs,graphicx}
\usepackage[dvipsnames]{xcolor}
\usepackage[cmtip,all,matrix,arrow,tips,curve]{xy}
\usepackage{comment}

\newif\ifarxivversion
\ifdefined\JOURNALVERSION
  \arxivversionfalse
\else
  \arxivversiontrue
\fi

\usepackage{hyperref}
\hypersetup{colorlinks=true,citecolor=ForestGreen,linkcolor=Maroon,urlcolor=NavyBlue}
\usepackage{mathtools}
\usepackage{mathpazo}
\usepackage[nameinlink,capitalize]{cleveref}
\usepackage{enumitem}
\usepackage{tikz-cd}
  
\numberwithin{equation}{section}
\newtheorem{teo}{Theorem}[section]
\newtheorem{pro}[teo]{Proposition}
\newtheorem{lem}[teo]{Lemma}
\newtheorem{cor}[teo]{Corollary}

\newtheorem{teoalpha}{Theorem}

\theoremstyle{definition}

\newtheorem{dfn}[teo]{Definition}
\theoremstyle{remark}
\newtheorem{rem}[teo]{Remark}

\crefname{lem}{lemma}{lemmas}
\Crefname{lem}{Lemma}{Lemmas}

\ifHideFoot

\newcommand{\Yano}[1]{}
\newcommand{\Shend}[1]{}

\else 

\newcommand{\marg}[1]{\normalsize{{
\color{red}\footnote{{\color{blue}#1}}}{\marginpar[\vskip
-.25cm{\color{red}\hfill\tiny\thefootnote$\implies$}]{\vskip
-.2cm{\color{red}$\impliedby$\tiny\thefootnote}}}}}
\newcommand{\Yano}[1]{\marg{(Yano) #1}}
\newcommand{\Shend}[1]{\marg{(Shend) #1}}

\fi

\newcommand{\C}{\mathbb{C}}
\newcommand{\Q}{\mathbb{Q}}

\newcommand{\suboplus}{%
  \mathrel{\vcenter{\offinterlineskip
    \halign{\hfil$##$\hfil\cr
      \scriptstyle\subset\cr
      \noalign{\kern 0.25ex}
      \oplus\cr
    }}}%
}

\author{Shend Zhjeqi}
\address{University of Michigan, Department of Mathematics, 
Ann Arbor, MI 48109, USA }
\email{shendzh@umich.edu}

\date{\today}

\newcommand{\PP}{\mathbb{P}}

\newcommand{\cP}{\mathcal{P}}

\newcommand{\cS}{\mathcal{S}}

\newcommand{\an}{\mathrm{an}}
\newcommand{\id}{\mathrm{id}}

\newcommand{\Mbar}{\overline{\mathcal M}}
\newcommand{\IC}{\operatorname{IC}}

\title[Supports for genus-one forgetful morphisms]
{Supports for Moduli Spaces of Curves of Genus 1}

\begin{document}

\begin{abstract}
Let $f_{m,n}: \overline{\mathcal M}_{1,m}\rightarrow \overline{\mathcal M}_{1,n}$ be the morphism forgetting the last $m-n$ markings, where $n\geq1$. We determine exactly which stable-graph strata occur as strict supports in
the decomposition theorem for the pushforward of the shifted constant Hodge module $f_{m,n,+}\mathbb{Q}_{\overline{\mathcal M}_{1,m}}[m]$. 
\end{abstract}

\maketitle

\section{Introduction}

Fix integers $m\geq n\geq1$, and let
\[
  f_{m,n}\colon \Mbar_{1,m}\longrightarrow\Mbar_{1,n}
\]
be the projective forgetful morphism constructed by Knudsen
\cite{Knudsen1983}.  Put $k=m-n$. For the purposes of detecting supports, it is not necessary to work with Hodge modules; we only need to remember the associated perverse sheaves.  

Recall, a stable graph $\Gamma$ of type $(g,n)$ is a connected finite graph with
$n$ labelled legs and an integer $g(v)\geq0$ at each vertex. If $n(v)$
counts the number of legs at the vertex $v$ plus the edges coming out of $v$ (a loop counts twice), then
\[
  b_1(\Gamma)+\sum_v g(v)=g,\qquad 2g(v)-2+n(v)>0\quad\text{for every }v.
\]

We write $\cS_\Gamma\subset\Mbar_{g,n}$ for the stratum of curves with dual graph isomorphic to $\Gamma$. Its codimension is
$e(\Gamma):=|E(\Gamma)|$ \cite[\S3.3]{AbramovichCaporasoPayne2015}. For an accessible introduction to the moduli of curves, see \cite{Schmitt2023ModuliCurves}.

A \emph{self-loop} is a loop whose endpoints are the same vertex.  In particular, note that a two-edge banana is not a self-loop.  Define
\[
  \eta(\Gamma):=
  \begin{cases}
    1,&\text{if $\Gamma$ has a self-loop},\\
    0,&\text{otherwise}.
  \end{cases}
\]

\begin{dfn}
    For the morphism $f_{m,n}:\Mbar_{1,m}\rightarrow \Mbar_{1,n}$, we will say that the map is of level $k:=m-n$. 
\end{dfn}

The purpose of this paper is to prove the following theorem:

\begin{teoalpha}[Genus-one support theorem]
\label{thm:main}
Let $m\geq n\geq 1$, and $k=m-n$.  For every stable graph
$\Gamma$ of type $(1,n)$, the closure $\overline{\cS}_\Gamma$ is a
strict support of
\[
  K_{m,n}:=(f_{m,n})_+\Q^H_{\Mbar_{1,m}}[m]
\]
if and only if
\begin{equation}
\label{eq:criterion}
  e(\Gamma)+2\eta(\Gamma)\leq k.
\end{equation}
Equivalently, the first level $k$ at which $\overline{\cS}_\Gamma$ occurs is
\[
  \mu(\Gamma)=
  \begin{cases}
    e(\Gamma),&\text{if $\Gamma$ has no self-loop},\\
    e(\Gamma)+2,&\text{if $\Gamma$ has a self-loop}.
  \end{cases}
\]
\end{teoalpha}

\begin{rem}
     If $\Gamma$ is a stable graph of type $(1,n)$, write $e(\Gamma)=|E(\Gamma)|$, and let $\eta(\Gamma)=1$ when $\Gamma$ has a self-loop and $0$ otherwise.  Theorem \ref{thm:main} is showing that the closure of the $\Gamma$-stratum occurs if and only if $e(\Gamma)+2\eta(\Gamma)\leq m-n$.
\end{rem}

The theorem refines, in genus one, results for
forgetful morphisms proved in \cite{Zhang2026} and in
\cite{ZDecomp-Theorem-for-curves}.  Note, this result only determines the strict
supports; it does not determine the multiplicities or the variations of Hodge structures that appear on those supports.

The reason for the dichotomy in the result is that for a genus-one graph, we have  \begin{equation}
\label{eq:genus-formula}
  1=\sum_{v\in V(\Gamma)}g(v)+b_1(\Gamma).
\end{equation}
Consequently, either $\Gamma$ is a tree with a unique genus-one vertex,
or every vertex has genus zero and the underlying graph has a unique
circuit; here, a \emph{circuit} is a nonempty closed edge path with no repeated
edges or vertices, except that the initial and final vertices coincide. The number of edges in a circuit will be called its \emph{length}.
A self-loop is precisely a circuit with length one, and a banana graph on two vertices forms a circuit of length two. 
\subsection{Outline of the Proof of Theorem A}
Set $c=e(\Gamma)$.  The Goresky-McPherson support 
estimate (\ref{prop:support-estimate})  says that if a support $\cS_{\Gamma}$ occurs in
perverse degree $a$, i.e. there is a summand of $^p\mathcal{H}^a(K_{m,n})$ that has strict support $\cS_{\Gamma}$, then $c+|a|\leq k$. In particular,
$c\leq k$. 

First, we treat graphs  $\Gamma$ that do not have any self-loops. Induction proves occurrence of $\cS_{\Gamma}$ when $k=c$.  Cutting separating edges reduces the problem to detecting supports for forgetful morphisms of moduli spaces of marked genus-zero curves and to forgetful morphisms with smaller values of $m,n$. The genus zero case has been completely described in \cite{ZDecomp-Theorem-for-curves} and so by induction, we can assume that $\Gamma$ is a circuit. In this case, cutting two edges gives two genus-zero trees; the genus-zero results and the computation done in \cite{ZDecomp-Theorem-for-curves} for the morphisms that forget two points supply the required summand.

Second, suppose that $\Gamma$ has a self-loop.  Choose a general point $x \in \cS_\Gamma$ that is represented by a marked
curve $x=[(C,P)]$, and let $(C_t,P_t)$ be obtained
by smoothing only the node corresponding to the self-loop.  Write $F_k(C,P)$ for the fiber of
$f_{n+k,n}$ over $(C,P)$.  The cospecialization map (Remark~\ref{rem:one-node-cosp})
\begin{equation}\label{cospecialization-map}  H^{2k}(F_k(C,P),\Q)
  \longrightarrow H^{2k}(F_k(C_t,P_t),\Q)\end{equation}
is an isomorphism by Lemma~\ref{lem:component-specialization}. On the other hand, a summand $IC_{\mathcal{S}_{\Gamma}}(\mathbb{V})[-a]$ supported on
$\overline{\cS}_\Gamma$ restricts to zero on the punctured smoothing
disk. Its stalk at $x$ therefore maps to zero under the canonical
morphism from the special stalk to nearby cycles.
In perverse degree $a$, we obtain that $\mathbb{V}_{[(C,P)]}$ injects into
$H^{k+c+a}(F_k(C,P),\Q)$.  So, if a summand $IC_{\mathcal{S}_{\Gamma}}(\mathbb{V})[-a]$ with $a=k-c$ occurs in $K_{n+k,n}$, it would give a nonzero kernel in the displayed map in Equation ~\ref{cospecialization-map}, contradicting that the cospecialization map is an isomorphism. Now, we have to show that the support $\cS_{\Gamma}$ does not show up when $k=c,c+1$ and that is shows up when $k=c+2$.

If $k=c$, the Goresky-McPherson support estimate (Proposition~\ref{prop:support-estimate}) allows only $a=0=k-c$, so the argument in the previous paragraph shows $\cS_{\Gamma}$ cannot show up when $k=c$.  

If $k=c+1$: For the sake of contradiction assume that there is a summand $IC_{\mathcal{S}_{\Gamma}}(\mathbb{V})[-a]$ in $K_{n+k,n}$. Again, by the Goresky McPherson support estimate, we know that the only possble values for $a$ are $a=-1,0,1$. By Lemma~\ref{lem:tate-parity}, the cohomology of the relevant fibers is mixed-Tate. Thus the variation of Hodge structures $\mathbb{V}$ has even weight. We also know that its weight is $k+c+a=2c+1+a$. So $a$ must be odd, therefore, excluding $a=0$.
By relative hard Lefschetz, we can assume that $a=1$. Then, $a=1=k-c$, and we obtain the contradiction as before by looking at the cospecialization map \ref{cospecialization-map}.

Now, we prove that $\cS_{\Gamma}$ occurs when $k=c+2$. Let $v$ be the vertex where the self-loop is based at. Remove the self-loop at $v$ and
insert a new genus-zero vertex $w$, join $v$ and $w$ by two edges, and put a new marking on $w$.  The resulting stable graph
$\widetilde\Gamma$ obtained this way has $n+1$ markings, $c+1$ edges, and no
self-loop.  So, by the previous case, we obtain $\cS_{\widetilde{\Gamma}}$ as a support in $K_{n+1+(c+1), n+1}$.  Now, forgetting the
marking on $w$ contracts this three-marked rational bridge and recovers
$\Gamma$. The induced map $\cS_{\widetilde\Gamma}\to\cS_\Gamma$
is an isomorphism and the map on the closures is finite. Thus the
coefficient local system has nonzero direct image on $\cS_\Gamma$. The composite
forgets $c+2$ markings and therefore concludes the proof.
\section{Decomposition-theorem conventions and the support bound}

Write
\[
  K_{m,n}:=(f_{m,n})_+\Q^H_{\Mbar_{1,m}}[m].
\]
The stack $\Mbar_{1,r}$ is smooth of dimension $r$, and the fibers of
$f_{m,n}$ have dimension $k=m-n$.  By the decomposition
theorem there is a noncanonical decomposition
\begin{equation}
\label{eq:decomp}
  K_{m,n}\simeq
  \bigoplus_{a\in\mathbb Z}\;
  \bigoplus_{Z}
  \IC_Z(\mathbb V_{Z,a})[-a],
\end{equation}
where the $\mathbb V_{Z,a}$ are semisimple polarizable variations on
dense smooth substacks of the irreducible supports $Z$.  We say that
$Z$ is a \emph{strict support} when one of these coefficient variations
is nonzero.

\begin{lem}[Graph-stratified constructibility]
\label{lem:graph-constructibility}
The complex $K_{m,n}$ is constructible for the stable-graph
stratification of $\Mbar_{1,n}$.  Consequently every strict support is the closure
of a graph stratum.
\end{lem}

\begin{proof}
See \cite[Lemma~2.4]{ZDecomp-Theorem-for-curves}.
\end{proof}

\begin{pro}[Corollary of Goresky-McPherson support estimate]
\label{prop:support-estimate}
If
$
\IC_{\overline{\cS}_\Gamma}(\mathbb V)[-a]
$
is a summand of $K_{m,n}$, then
\begin{equation}
\label{eq:support-estimate}
  e(\Gamma)+|a|\leq k.
\end{equation}
In particular, is $\overline{\cS}_\Gamma$ is a support, then
$e(\Gamma)\leq k$.
\end{pro}

\begin{proof}
See \cite[Thm. ~7.3.1]{Ngo2010} or \cite[Lem. 2.2]{ZDecomp-Theorem-for-curves}.
\end{proof}

\section{Top-dimensional fiber cycles}
\label{sec:top-cycles}

Let $[(C,P)]\in\cS_\Gamma$ be the geometric point represented by a
stable $n$-marked curve $(C,P)$, where
$P=(p_i)_{i=1}^n$ is the labelled collection of distinct smooth closed
points of $C$.  Write
\[
  F_k(C,P):=f_{n+k,n}^{-1}([(C,P)]).
\]
For a finite set $A$, let $\Q[A]$ be the vector space with basis
$A$.  For $k\geq0$, write
\[
  A^k:=\operatorname{Map}(\{1,\ldots,k\},A),
\]
with $A^0$ a singleton. For any finite set $A$, equip $\Q[A]$ with the inner product for
which the basis $A$ is orthonormal, and equip its tensor powers with the obvious inner product.

\begin{rem}\label{rem:one-node-cosp}
    After passing to an
analytic étale chart, choose a one-parameter deformation
$(C_t,P_t)$ of $(C_0,P_0)=(C,P)$ smoothing precisely the node indexed by $e$; here,
$P_t=(p_i(t))_{i=1}^n$ is given by the marking sections.  Let
\[
  \pi_e\colon
  \mathcal F_e:=\Mbar_{1,n+k}\times_{\Mbar_{1,n}}\Delta_{t_e}
  \longrightarrow\Delta_{t_e}
\]
be the pullback of $f_{n+k,n}$ to the disk, and write
$\iota\colon\{0\}\hookrightarrow\Delta_{t_e}$ and
$j\colon\Delta_{t_e}^*\hookrightarrow\Delta_{t_e}$.  By \eqref{eq:canonical-special-to-nearby},
\[
  \iota^*R\pi_{e,*}\Q
  \longrightarrow
  \psi_t\bigl(R\pi_{e,*}\Q\bigr).
\]
This is the \emph{cospecialization map}
\[
  \operatorname{cosp}^{2k}_e\colon
  H^{2k}\bigl(F_k(C,P),\Q\bigr)
  \longrightarrow
  H^{2k}\bigl(F_k(C_t,P_t),\Q\bigr).
\]
\end{rem}

\begin{lem}
\label{lem:component-colorings}
There is a natural identification
\begin{equation}
\label{eq:top-cohomology}
  H^{2k}\bigl(F_k(C,P),\Q\bigr)
  \cong \Q[V(\Gamma)^k](-k)
  \cong \Q[V(\Gamma)]^{\otimes k}(-k).
\end{equation}
Thus the top-dimensional irreducible components of $F_k(C,P)$ are indexed
by functions $\{1,\ldots,k\}\to V(\Gamma)$.
\end{lem}

\begin{proof}
For each $i\in\{1,\ldots,k\}$, forget all new markings except
$n+i$.  Using the identification of $\Mbar_{1,n+1}\to \Mbar_{1,n}$ with the
universal stable curve, the product of the resulting morphisms gives a
proper map
\[
  \rho_C\colon F_k(C,P)\longrightarrow C^k
\]
that records the locations of the forgotten markings on the stabilized
curve.  For any $v\in V(\Gamma),$ let $C_v$ be the corresponding irreducible component of $C$.  Over the locus where the $k$ points are distinct smooth points,
disjoint from the retained markings and the nodes, $\rho_C$ is an
isomorphism. For a function $b\colon\{1,\ldots,k\}\to V(\Gamma)$, put
\[
  C_b:=C_{b(1)}\times\cdots\times C_{b(k)}\subset C^k
\]
and let $U_b\subset C_b$ be the dense open locus of such tuples.  The
varieties $C_b$ are exactly the $k$-dimensional irreducible components
of $C^k$, and $\rho_C^{-1}(U_b)\to U_b$ is an isomorphism.

Note, $F_k(C,P)\to F_{k-1}(C,P)$ is flat and is the base change of the universal curve so inductively it suffices to show that the components listed are dense in general fibers of $F_{k}(C,P)\to F_{k-1}(C,P)$, which follows easily by the paragraph above. So, the closures $Z_b:=\overline{\rho_C^{-1}(U_b)}$ are exactly the irreducible components of $F_k(C,P)$ and have dimension $k$.
\end{proof}

For an edge $e\in E(\Gamma)$, let
\[
  q_e\colon V(\Gamma)\longrightarrow V(\Gamma/e)
\]
be the map on vertices induced by contracting $e$, and define
\begin{equation}
\label{eq:re}
  r_e\colon\Q[V(\Gamma)]\longrightarrow\Q[V(\Gamma/e)],
  \qquad r_e([x])=[q_e(x)],
\end{equation}
and
\begin{equation}
\label{eq:ie}
  i_e\colon\Q[V(\Gamma/e)]\longrightarrow\Q[V(\Gamma)],
  \qquad i_e([y])=\sum_{x\in q_e^{-1}(y)}[x].
\end{equation}
For the vertex-basis scalar products, $i_e$ is the adjoint of $r_e$.
If $e$ joins distinct vertices $u$ and $v$, then
$i_e(r_e[u])=[u]+[v]$.  If $e$ is a self-loop, then $q_e$,
$r_e$, and $i_e$ are identity maps. 

Abusing notation, we will denote by $q_e$ the induced map $q_e:V(\Gamma)^k\to V(\Gamma/e)^k$ for all $k.$

\begin{lem}[Specialization of cycles]
\label{lem:component-specialization}
Fix a nearby fiber $(C_t,P_t)$ as in Remark \ref{rem:one-node-cosp} that smoothing precisely the node indexed by $e.$ For $a=(a_1,\cdots, a_k)\in V(\Gamma/e)^k$, write $Z_a(t)$ for
the component of $F_k(C_t,P_t)$ indexed by $a$ in proof of Lemma~\ref{lem:component-colorings}. Let $C_{t,v}$ denote the component of $C_t$ indexed by $v\in V(\Gamma/e)$. At a general
point of $Z_a(t)$, the $i$-th forgotten marking under $\rho_{C_t}$ lies on the component
indexed by $a(i)$. For $b\in V(\Gamma)^k$, define $Z_b(0)$ in the same
way on the special fiber. Under homological specialization,
\begin{equation}
\label{eq:component-specialization}
  \operatorname{sp}_{e,*}[Z_a(t)]
  =\sum_{q_e (b)=a}[Z_b(0)].
\end{equation}
If $e$ is not a self-loop, i.e. it merges two vertices $u$ and $v$ into a vertex $w$, replace each occurrence of $w$
in $(a(1),\ldots,a(k))$ independently by $u$ or $v$.
Every other entry has a unique lift. If $e$ is a self-loop, the sum
has the single term $[Z_a(0)]$.

Homological specialization is $i_e^{\otimes k}$.
Dually, cohomological cospecialization is $r_e^{\otimes k}$.
\end{lem}

Section~\ref{app:component-proof} proves the formula using the specialization
map that is described in Lemma~\ref{lem:specialization-duality}.

Using the maps $i_e$ in \eqref{eq:ie}, define
\begin{equation}
\label{eq:primitive-quotient}
  \cP_{\Gamma,k}:=
  \frac{\Q[V(\Gamma)]^{\otimes k}}
  {\displaystyle\sum_{e\in E(\Gamma)}
    \operatorname{im}\bigl(i_e^{\otimes k}\bigr)}.
\end{equation}

\begin{rem}
Since $i_e$ is adjoint to $r_e$, it follows that 
\[
  \cP_{\Gamma,k}\simeq
  \bigcap_{e\in E(\Gamma)}\ker\bigl(r_e^{\otimes k}\bigr)
  =
  \left(\sum_{e\in E(\Gamma)}
  \operatorname{im}\bigl(i_e^{\otimes k}\bigr)\right)^{\!\perp}.
\]
\end{rem}

$\cP_{\Gamma,k}$ is the quotient of fiber's top homology group by the images of specialization from the one-node smoothings of the fiber.

\begin{lem}[Extremal top-cycle obstruction]
\label{lem:support-detection}
Let $\Gamma$ be a stable $(1,n)$ graph. Let $x\in \cS_{\Gamma}$. Let $c=e(\Gamma)$ and $k\geq c$. Let $IC_{\overline{\cS}_\Gamma}(\mathbb{V})[-a]$ be a summand in $K_{n+k,n}$. If it occurs in the extremal perverse degree, i.e.
$a=k-c$, then the Hodge structure $\mathbb{V}_x$ embeds in
$\cP_{\Gamma,k}(-k)$.  Consequently,
\[
  \cP_{\Gamma,k}=0
  \quad\Longrightarrow\quad
  \overline{\cS}_\Gamma\text{ does not occur in degree }a=k-c.
\]
\end{lem}

\begin{proof}
 Suppose that $A:=\IC_{\overline{\cS}_\Gamma}(\mathbb V)[-(k-c)]$ 
is a nonzero direct summand of $K_{n+k,n}$.
Pass to an étale cover
$U\to \Mbar_{1,n}$.  Choose a closed point
$x\in \cS_\Gamma\times_{\Mbar_{1,n}}U$. Let
$(C,P)$ be the marked curve represented by $x$.  By
\cite[\S 7.1]{AbramovichCaporasoPayne2015}, We know that etale-locally at $x$,
\[
  \overline{\cS}_\Gamma
  =\{t_{e'}=0\text{ for every } e'\in E(\Gamma)\},
\]
where $t_{e'}$ is a local equation so that $t_{e'}=0$ is the locus along which the node indexed by $e'$ is not smoothed.
Fix an edge $e$ and choose a small analytic disk
$d_e\colon\Delta\to U^{\an}$ centered at $x$, with coordinate $t$, such that
\[
  t_e=t,\qquad t_{e'}=0\quad(e'\neq e).
\]
This disk smooths precisely the node $e$. For a constructible
complex $B$ on $U^{\an}$, let
\[
  \operatorname{cosp}^{j}_{e,B}\colon
  \mathcal H^j(B_x)
  \longrightarrow
  \mathcal H^j\!\left(\psi_t(d_e^*B)\right)
\]
be $\mathcal H^j(\gamma_{d_e^*B})$, where $\gamma$ is the canonical morphism of \eqref{eq:canonical-special-to-nearby}.

Put
\[
  \mathscr G:=\mathcal H^{k-n}(K_{n+k,n}).
\]
Proper base change gives $\mathscr G_x=H^{2k}(F_k(C,P),\Q)$.
In the component bases, Lemma~\ref{lem:component-specialization} identifies $\operatorname{cosp}^{k-n}_{e,K_{n+k,n}}$ with $r_e^{\otimes k}$.

Since $\dim\overline{\cS}_\Gamma=n-c$, on $\cS_\Gamma$, where $\mathbb V$ is defined (by constructibility), we have $\mathcal H^{k-n}(A)=\mathbb{V}$.  Let
$\alpha\colon A\hookrightarrow K_{n+k,n}$ be a split inclusion and
choose a retraction $\beta\colon K_{n+k,n}\to A$, so that
$\beta\circ\alpha=\id_A$. Writing $i_x$ for the inclusion of $x$, apply
$H^{k-n}i_x^*$ to this identity. It follows that
$$H^{k-n}(i_x^*\alpha)\colon\mathbb V_x\to H^{2k}(F_k(C,P),\Q)$$
is a split injection of Hodge structures.

Since $d_e(\Delta^*)$ is disjoint from $\overline{\cS}_\Gamma$,
$d_e^*A$ vanishes on $\Delta^*$, so $\psi_t(d_e^*A)=0$.
Applying the canonical morphism \eqref{eq:canonical-special-to-nearby}
to $d_e^*\alpha$ on the underlying rational complexes and taking cohomology gives the commutative square
\[
\begin{tikzcd}[column sep=large]
  \mathbb V_x
    \arrow[r,hook,"H^{k-n}(i_x^*\alpha)"]
    \arrow[d,"\operatorname{cosp}^{k-n}_{e,A}"']
  & \mathscr G_x
    \arrow[d,"\operatorname{cosp}^{k-n}_{e,K_{n+k,n}}"]
  \\
  0 \arrow[r]
  & \mathcal H^{k-n}\!\left(
      \psi_t(d_e^*K_{n+k,n})
    \right).
\end{tikzcd}
\]
It follows that 
\[
  \mathbb V_x\hookrightarrow
  \bigcap_{e\in E(\Gamma)}\ker(r_e^{\otimes k})(-k)
  \simeq\cP_{\Gamma,k}(-k).
\]
Hence $\cP_{\Gamma,k}=0$ excludes such a summand.

\end{proof}

\section{Graphs without self-loops}

\begin{pro}
\label{prop:no-self-loop}
If $\Gamma$ has no self-loop, then
\[
  \overline{\cS}_\Gamma\text{ occurs in }K_{n+k,n}
  \quad\Longleftrightarrow\quad
  e(\Gamma)\leq k.
\]
When $e(\Gamma)\leq k$, there is a summand with support $\overline{\cS_{\Gamma}}$ and in perverse degree
$a=k-e(\Gamma)$.
\end{pro}

\begin{proof}
Necessity is Proposition~\ref{prop:support-estimate}.  Put
$c=e(\Gamma)$.  We induct on $c$ to prove that there is a
nonzero unshifted summand
\begin{equation}
\label{eq:loopless-minimal-summand}
  K_{n+c,n}\supset
  \IC_{\overline{\cS}_\Gamma}(\mathbb V_\Gamma).
\end{equation}
For $c=0$, this follows from
$K_{n,n}=\Q^H_{\Mbar_{1,n}}[n]$.

Suppose $c>0$.  If $\Gamma$ has a separating edge, cut one such
edge and put $r=1$.  Otherwise $\Gamma$ is a cycle of length
at least two with genus-zero vertices; cut two distinct cycle edges
and put $r=2$. This cutting replaces each half-edge of a cut edge by a leg.
We obtain two stable graphs $\Gamma_0,\Gamma_1$. Let the old leg sets be $I_0,I_1$ respectively. Note that the graphs we produced, besides the old leg sets, they have $r$ new legs.
Their genera are $(g_0,g_1):=(g(\Gamma_0),g(\Gamma_1))=(0,1)$ when $r=1$, and
$(g_0,g_1):=(g(\Gamma_0),g(\Gamma_1))=(0,0)$ when $r=2$.  In the latter case, both $I_i$
are nonempty.  Set $c_i=e(\Gamma_i)$.
Then
\[
  I_0\sqcup I_1=\{1,\ldots,n\},
  \qquad c_0+c_1=c-r.
\]
Set $N=n+c-r$, and choose a partition
$A_0\sqcup A_1=\{n+1,\ldots,N\}$ with $|A_i|=c_i$. Label the new legs on each graph by
$J=\{\bullet_1,\ldots,\bullet_r\}$.  Define
\[
  Y_A=\prod_{i=0}^1\Mbar_{g_i,I_i\sqcup A_i\sqcup J},
  \qquad
  Y=\prod_{i=0}^1\Mbar_{g_i,I_i\sqcup J}.
\]
Let $h\colon Y_A\to Y$ forget $A_i$ on the $i$-th factor for $i=0,1$. For $r=1$, let $G$ be the trivial group.  For $r=2$, let
$G=\mathbb Z/2\mathbb Z$ act on both products by simultaneously
exchanging $\bullet_1$ and $\bullet_2$ in the two factors.
The map $h$ is equivariant.  Put
$\mathcal Q_A=[Y_A/G]$ and $\mathcal Q=[Y/G]$, with quotient
maps $p_A,p$, and let $\bar h\colon\mathcal Q_A\to\mathcal Q$
be induced by $h$.  We have finite representable maps $\bar b_N,\bar b_n$ and a commutative diagram
\[
\begin{tikzcd}[column sep=large]
  Y_A \arrow[r,"p_A"] \arrow[d,"h"']
  &\mathcal Q_A \arrow[r,"\bar b_N"] \arrow[d,"\bar h"']
  &\Mbar_{1,N} \arrow[d,"f_{N,n}"]\\
  Y \arrow[r,"p"']
  &\mathcal Q \arrow[r,"\bar b_n"']
  &\Mbar_{1,n}.
\end{tikzcd}
\]
Furthermore, the left square is Cartesian: pulling back along $Y\to[Y/G]$
trivializes the same $G$-torsor in both quotient stacks. 
Also, by construction and the fact that the left square is cartesian, the map $\bar h$ is projective.

Now, let $B$ be the two-vertex graph of type $(1,N)$ with genera
$g_i$, markings $I_i\sqcup A_i$, and $r$ edges joining its
vertices.  The map $\bar b_N$ identifies $\mathcal Q_A$ with
the normalization of
$Z_B=\overline{\cS}_B\subset\Mbar_{1,N}$. The universal-curve formula for $r=1$ and the banana term of the
level-two formula for $r=2$ give
\[
  K_{N+r,N}\supset
  \IC_{Z_B}(\Q)(-r)
  \simeq(\bar b_N)_+\IC_{\mathcal Q_A}(\Q)(-r)
\]
\cite[Theorems~4.2 and~6.1]{ZDecomp-Theorem-for-curves}.
The last isomorphism follows because normalization is finite and birational.  Set
\[
  L=\bar h_+\IC_{\mathcal Q_A}(\Q)(-r).
\]
Applying $(f_{N,n})_+$ to the split summand above we obtain
\[
  K_{n+c,n}\supset
  (f_{N,n})_+(\bar b_N)_+\IC_{\mathcal Q_A}(\Q)(-r)
  \simeq(\bar b_n)_+L.
\]

It remains to detect the desired support in $L$.  The quotient
maps $p_A,p$ are finite \'{e}tale, so their pullbacks are
perverse $t$-exact.  Proper base change gives
\[
  p^*L\simeq
  h_+p_A^*\IC_{\mathcal Q_A}(\Q)(-r)
  \simeq h_+\IC_{Y_A}(\Q)(-r).
\]
The genus-zero formula
\cite[Theorem~3.3]{ZDecomp-Theorem-for-curves} describes the decomposition in the case that $Y_A,Y$ are only products of moduli spaces of genus zero curves. This, together with the
induction hypothesis for the genus-one factor when $r=1$, give 
a nonzero summand with support
\[
  T=\overline{\cS}_{\Gamma_0}\times
    \overline{\cS}_{\Gamma_1}\subset Y,
\]

so $T$ is a strict support of
$p^*{}^p\!\mathcal H^0(L)={}^p\!\mathcal H^0(p^*L)$. Consequently some nonzero summand $\mathcal{P}$ of ${}^p\!\mathcal H^0(L)$ has strict
support $p(T)$.  By the decomposition theorem,
$\mathcal{P}$ is an unshifted direct summand of $L$.

The finite map $\bar b_n$ maps $p(T)$ onto
$\overline{\cS}_\Gamma$.  Thus $(\bar b_n)_+\mathcal{P}$
is summand of $K_{n+c,n}$ with that strict support. This proves
\eqref{eq:loopless-minimal-summand}.

Finally write $k=c+q$.  The full-support term corresponding to the top cohomology of the fibers (see
\cite[Theorem~4.2]{ZDecomp-Theorem-for-curves}), iterating the decomposition $q$
times, gives
\[
  (f_{n+k,n+c})_+\Q^H_{\Mbar_{1,n+k}}[n+k]
  \supset\Q^H_{\Mbar_{1,n+c}}[n+c](-q)[-q].
\]
Applying $(f_{n+c,n})_+$ and using
\eqref{eq:loopless-minimal-summand} yields
\[
  K_{n+k,n}\supset
  \IC_{\overline{\cS}_\Gamma}(\mathbb V_\Gamma)(-q)[-q].
\]
Thus the support occurs for a summand living in perverse degree $q=k-c$, as claimed.
\end{proof}

\section{Graphs with a self-loop}

Suppose now that $\Gamma$ has a self-loop.  By
\eqref{eq:genus-formula}, every vertex of $\Gamma$ has genus zero and
$b_1(\Gamma)=1$.  In genus one there can be at most one self-loop.
The following lemma is key for showing the "only if" part of Theorem \ref{thm:main}.
\begin{lem}
\label{lem:tate-parity}
Let $\Gamma$ be a stable genus-one graph with a self-loop. For every $[(C,P)]\in\cS_\Gamma$, the groups
$H^j(F_k(C,P),\Q)$ are mixed Tate for all $j$. Consequently, every VHS $\mathbb{V}$ whose support is $\overline{\cS}_\Gamma$ and that is a summand of $K_{n+k,n}$ (up to shift and taking intersection complexes) has even weight.
\end{lem}

\begin{proof}
Put $c=e(\Gamma)$, $Z=\overline{\cS}_\Gamma$, and
$d=\dim Z=n-c$. Let $\IC_Z(\mathbb V)[-a]$ be a summand of
$K_{n+k,n}$. Fix $x=[(C,P)]\in\cS_\Gamma$ and put $F=F_k(C,P)$.
Each component of the normalization of $C$ is a $\mathbb{P}^1$.
Let $C_v$ be the component corresponding to $v\in V(\Gamma)$. Write $D_v$ for the markings coming from $P$  on the component $\widetilde{C}_v$ and also including the nodes of $C$ but on $\widetilde{C}_v$.
Stability gives $|D_v|\geq3$.

Stratify $F$ by the dual graph of the curves being parametrized. Appendix~\ref{app:labelled-fiber} describes each stratum as a finite
quotient of a disjoint union of products of the form
\[
  \prod_{v\in V(\Gamma)} \operatorname{Conf}_{I_{v,\Gamma'}}(\PP^1\setminus D_v)
  \ \times\!\prod_{w\in W_{\Gamma'}}\mathcal M_{0,s_w}.
\]
The first type of factors record the positions of the markings that are forgotten under $\rho_C$ and that live on a chosen component $C_v$ and also the positions of the attachment points of other components to $C_v$. The second
factors parametrize the contracted rational components with their markings.

It is well known that each configuration space is affine and is the complement of a hyperplane arrangement. The same also holds for
$\mathcal M_{0,s}$ by fixing three markings at $0,1,\infty$.
The cohomology in degree $j$ of such a complement has type $(j,j)$
\cite[p.~931]{Shapiro1993}. By Poincar\'e duality and K\"unneth, the
compactly supported cohomology of each product is mixed Tate. The cohomology of the finite quotient of the product above takes invariants of the cohomology of the product above. So, each stratum has mixed-Tate
compactly supported cohomology. The localization sequences for the
finite stratification now give the same assertion for $F$, since
mixed-Tate Hodge structures are closed under subquotients and extensions.
As $F$ is proper, $H^j(F,\Q)=H_c^j(F,\Q)$.

Finally, choose $x$ where $\mathbb V$ is defined.
Then $\IC_Z(\mathbb V)_x=\mathbb V_x[d]$. Take the stalk at
$x$ for the summand inclusion $\IC_Z(\mathbb V)[-a]\subset K_{n+k,n}$ and
apply proper base change. This shows $\mathbb V_x$ is a direct summand of
\[
  H^{n+k+a-d}(F,\Q)=H^{k+c+a}(F,\Q),
\]
which has been shown to be mixed Tate in Lemma \ref{lem:tate-parity}.
Thus, $\mathbb{V}_x$ is mixed Tate. Since it is also pure, it is a pure Tate Hodge structure of even weight.
\end{proof}

\begin{pro}[The two-level delay]
\label{prop:self-loop-exclusion}
If $\Gamma$ has a self-loop, then
$\overline{\cS}_\Gamma$ does not occur in $K_{n+k,n}$ for
$k\leq e(\Gamma)+1$.
\end{pro}

\begin{proof}
For ease of writing, set $c=e(\Gamma)$. Let $e_0$ be the self-loop.  Since $i_{e_0}=\id$, we have
$i_{e_0}^{\otimes k}=\id$.  So,
\begin{equation}
\label{eq:self-loop-P-zero}
  \cP_{\Gamma,k}=0
  \qquad\text{for every }k.
\end{equation}

If $k<c$, \ref{prop:support-estimate} excludes the support.  If
$k=c$, the same estimate forces $a=0=k-c$.  This is precisely the
extremal degree in \ref{lem:support-detection}; together with
\eqref{eq:self-loop-P-zero}, that lemma excludes the support.  Thus the
support cannot occur for $k=c$.

It remains to consider $k=c+1$.  Suppose that the support occurs in
perverse degree $a$.  The support estimate gives $|a|\leq1$.
The pure Hodge module ${}^p\!\mathcal H^a(K_{n+k,n})$ has weight
$n+k+a$.  If a summand supported on $\overline{\cS}_\Gamma$ is generically a VHS of weight $w$, then
\begin{equation}
\label{eq:weight-equation}
  w=(n+k+a)-(n-c)=k+c+a=2c+1+a.
\end{equation}
By \ref{lem:tate-parity}, $w$ is even; hence $a$ is odd, so
$a=\pm1$. Without loosing generality, by relative hard Lefschetz, $a=1.$  Therefore, the support occurs in the extremal perverse degree $1=k-c$. But by \ref{lem:support-detection}, this would imply $\cP_{\Gamma,k}\neq0$. This contradicts
\eqref{eq:self-loop-P-zero}. Hence, we are done.
\end{proof}

We now prove occurrence at the next level.

\begin{pro}
\label{prop:self-loop-occurrence}
If $\Gamma$ has a self-loop and $k\geq e(\Gamma)+2$, then
$\overline{\cS}_\Gamma$ is a strict support of $K_{n+k,n}$.
\end{pro}

\begin{proof}
Let $e$ be the self-loop at a vertex $v$.  Form a stable graph
$\widetilde\Gamma$ of type $(1,n+1)$ as follows.  Add a genus zero vertex $w$ in the middle of what is the edge $e$ in $\Gamma$ and so now we have obtained two parallel edges connecting $v$ to $w$. Place the new marking $n+1$ on $w$. Note, $\widetilde{\Gamma}$ is stable, and
\[
  e(\widetilde\Gamma)=e(\Gamma)+1,
  \qquad
  \widetilde\Gamma\text{ has no self-loop}.
\]

Factor the forgetful morphism as
\[
  \Mbar_{1,n+k}
  \xrightarrow{\ f_{n+k,n+1}\ }
  \Mbar_{1,n+1}
  \xrightarrow{\ f_{n+1,n}\ }
  \Mbar_{1,n}.
\]
The first map forgets $k-1\geq e(\Gamma)+1
=e(\widetilde\Gamma)$ markings.  By Proposition~\ref{prop:no-self-loop}, its
decomposition contains a nonzero summand with strict support
$\overline{\cS}_{\widetilde\Gamma}$.

Set
\[
  Z'=\overline{\cS}_{\widetilde\Gamma},
  \qquad
  Z=\overline{\cS}_\Gamma,
  \qquad
  q=f_{n+1,n}|_{Z'}\colon Z'\longrightarrow Z.
\]

The finite morphism $q$, on the open strata, it is an isomorphism. This gives us a nonzero summand of $K_{n+k,n}$ on  $Z$.
\end{proof}

\begin{proof}[Proof of Theorem \ref{thm:main}]
If $\Gamma$ has no self-loop, the assertion is
Lemma \ref{prop:no-self-loop}.  If it has a self-loop, necessity is
Lemma \ref{prop:self-loop-exclusion}, and sufficiency is
Lemma \ref{prop:self-loop-occurrence}.
\end{proof}

\begin{cor}
\label{cor:all-strata}
Every stable-graph stratum of $\Mbar_{1,n}$ occurs as a strict support
for $f_{m,n}$ if and only if
\[
  m-n\geq n+2,
  \qquad\text{equivalently}\qquad
  m\geq2n+2.
\]
\end{cor}

\begin{proof}
Every graph stratum has codimension at most
$\dim\Mbar_{1,n}=n$, so Theorem \ref{thm:main} gives
$\mu(\Gamma)\leq n+2$.  This bound is sharp: For every
$n\geq1$ there is a stable graph of type $(1,n)$ with a self-loop and exactly
$n$ edges. Hence, we are done.
\end{proof}

\appendix

\section{Specialization and Verdier duality}
\label{app:specialization-duality}

Let $\pi\colon\mathcal X\to\Delta$ be a proper complex-analytic
family over a disk.  Put $\mathcal K=R\pi_*\Q_{\mathcal X}$, and write
$i\colon\{0\}\hookrightarrow\Delta$ and
$j\colon\Delta^*\hookrightarrow\Delta$.  We recall the definition of the nearby
cycles: if $p\colon\widetilde{\Delta^*}\to\Delta^*$ is the universal
cover and $\widetilde j=j\circ p$, then
\[
  \psi_t\mathcal K=i^*R\widetilde j_*\widetilde j^*\mathcal K.
\]
The adjunction unit defines
\begin{equation}
\label{eq:canonical-special-to-nearby}
  \gamma_{\mathcal K}\colon i^*\mathcal K\longrightarrow\psi_t\mathcal K.
\end{equation}

After shrinking $\Delta$, the cohomology sheaves of $\mathcal K$ are local
systems on $\Delta^*$. Fix $t\in\Delta^*$ and a lift $\tilde t$ to the
universal cover. Write $L=\widetilde j^*\mathcal K$. We have
\[
  \psi_t\mathcal K
  \xleftarrow{\ \sim\ } R\Gamma(\widetilde{\Delta^*},L)
  \xrightarrow{\ \sim\ } L_{\tilde t}=\mathcal K_t .
\]

\begin{lem}[Specialization and duality]
\label{lem:specialization-duality}
For every $q$, the morphism
\begin{equation}
\label{eq:dual-specialization}
  \mathbb D_{\mathrm{pt}}(\gamma_{\mathcal K})\colon
  \mathbb D_{\mathrm{pt}}\psi_t\mathcal K
  \longrightarrow
  \mathbb D_{\mathrm{pt}}i^*\mathcal K
\end{equation}
induces a map
\[
  \operatorname{sp}_{\pi,q}\colon
  H_q^{\mathrm{BM}}(\mathcal X_t,\Q)
  \longrightarrow H_q^{\mathrm{BM}}(\mathcal X_0,\Q).
\]
It is transpose to
\[
  \operatorname{cosp}_{\pi}^{q}
  :=\mathcal H^q(\gamma_{\mathcal K})\colon
  H^q(\mathcal X_0,\Q)\longrightarrow H^q(\mathcal X_t,\Q).
\]
In particular,
\begin{equation}
\label{eq:specialization-adjointness}
  \langle\operatorname{cosp}_{\pi}^{q}(\alpha),z\rangle
  =\langle\alpha,\operatorname{sp}_{\pi,q}(z)\rangle .
\end{equation}

If $\pi_{\mathcal Y}\colon\mathcal Y\to\Delta$ is another proper
family and $h\colon\mathcal X\to\mathcal Y$ is proper over
$\Delta$, then
\begin{equation}\label{Diagram-naturality-specialization}
\begin{tikzcd}[column sep=large]
 H_q^{\mathrm{BM}}(\mathcal X_t,\Q)
   \arrow[r,"\operatorname{sp}_{\pi,q}"]
   \arrow[d,"(h_t)_*"']
 & H_q^{\mathrm{BM}}(\mathcal X_0,\Q)
   \arrow[d,"(h_0)_*"]\\
 H_q^{\mathrm{BM}}(\mathcal Y_t,\Q)
   \arrow[r,"\operatorname{sp}_{\pi_{\mathcal Y},q}"']
 & H_q^{\mathrm{BM}}(\mathcal Y_0,\Q)
\end{tikzcd}
\end{equation}

commutes.

Finally, let $\mathcal W\subset\mathcal X$ be a reduced closed
subfamily, flat of relative dimension $d$ over $\Delta$, and suppose that
$W_t=\mathcal W\times_\Delta\{t\}$ is a reduced irreducible
component of $\mathcal X_t$ for $t\ne0$.  If
$[\mathcal W_0]=\sum_\lambda m_\lambda[W_\lambda]$ is its
cycle-theoretic special fiber, then
\begin{equation}
\label{eq:specialization-fundamental-class}
  \operatorname{sp}_{\pi,2d}[W_t]
  =\sum_\lambda m_\lambda[W_\lambda].
\end{equation}
\end{lem}

\begin{proof}
For a compact complex-analytic space $T$, Verdier duality gives
\[
  H_q^{\mathrm{BM}}(T,\Q)
  \simeq
  \mathcal H^{-q}\!
    \left(\mathbb D_{\mathrm{pt}}R\Gamma(T,\Q)\right)
  \simeq H^q(T,\Q)^\vee,
\]
see \cite[Definition~3.3.14 and Corollary~3.3.15]{Dimca2004}.
The fibers of $\pi$ are compact.  On a point,
$\mathbb D_{\mathrm{pt}}=R\operatorname{Hom}_{\Q}(-,\Q)$;
thus $\mathcal H^{-q}(\mathbb D_{\mathrm{pt}}\gamma_{\mathcal K})$
is $\mathcal H^q(\gamma_{\mathcal K})^\vee$.  This proves
\eqref{eq:specialization-adjointness}.

For the naturality asserted in Diagram (\ref{Diagram-naturality-specialization}), the adjunction unit
$\Q_{\mathcal Y}\to Rh_*\Q_{\mathcal X}$ induces
\[
  u\colon \mathcal K_{\mathcal Y}:=
       R\pi_{\mathcal Y,*}\Q_{\mathcal Y}
       \longrightarrow
       R\pi_{\mathcal Y,*}Rh_*\Q_{\mathcal X}
       \simeq \mathcal K_{\mathcal X}.
\]
Naturality of the adjunction unit defining $\gamma$ gives the
commutative square
\[
\begin{tikzcd}[column sep=large]
 i^*\mathcal K_{\mathcal Y}\arrow[r,"\gamma_{\mathcal K_{\mathcal Y}}"]
    \arrow[d,"i^*u"']
 &\psi_t\mathcal K_{\mathcal Y}\arrow[d,"\psi_t(u)"]\\
 i^*\mathcal K_{\mathcal X}\arrow[r,"\gamma_{\mathcal K_{\mathcal X}}"']
 &\psi_t\mathcal K_{\mathcal X}.
\end{tikzcd}
\]
Take stalks of this diagram at $\tilde t$. The
right vertical map is identified with $u_t$, and the left vertical is identified with $u_0$. For both $s=0,t$, proper base change identifies $u_s$ with the
pullback $h_s^*:R\Gamma(\mathcal Y_s,\Q)\to R\Gamma(\mathcal X_s,\Q)$. As fibers are proper, the
duals of these maps are $(h_0)_*$ and $(h_t)_*$ respectively. So, dualizing the square proves Diagram \eqref{Diagram-naturality-specialization}.

Apply Diagram \eqref{Diagram-naturality-specialization} to the closed immersion
$\iota\colon\mathcal W\hookrightarrow\mathcal X$. Writing $p=\pi|_{\mathcal W}$, we obtain
\[
  \operatorname{sp}_{\pi,2d}\bigl((\iota_t)_*[W_t]\bigr)
  =(\iota_0)_*\operatorname{sp}_{p,2d}[W_t].
\]
Thus it suffices to compute the specialization of the fundamental
class of the entire fiber $W_t$ inside the family $\mathcal W$. Now we identify this map (see \cite[\S3.6]{Verdier1976}). Since $p$ is proper, we may write
\[
  \mathscr L=R^{2d}p_*\Q_{\mathcal W}=R^{2d}p_!\Q_{\mathcal W}.
\]
For $s=0,t$, the map
\[
  e_s\colon\Gamma(\Delta,\mathscr L)
       \longrightarrow \mathscr L_s\simeq H^{2d}(W_s,\Q)
\]
sends a section to its germ at $s$ and uses proper base change
for the last identification. Since $\mathscr L$ is locally
constant on the punctured disk, $e_0$ is an isomorphism
\cite[\S3.6, pp.~147--148]{Verdier1976}.
If $\sigma$ is a section of $\mathscr L$, the nearby-cycle morphism
takes its germ at $0$ to the germ at $\tilde t$ of its pullback to
the universal cover. Thus
$\operatorname{cosp}_{p}^{2d}(e_0(\sigma))=e_t(\sigma)$.
Verdier defines his homological specialization by
$(e_0^\vee)^{-1}e_t^\vee
  =(e_t e_0^{-1})^\vee$, see
\cite[\S3.6, Definition~3.6.1]{Verdier1976}.
By \eqref{eq:specialization-adjointness}, this is exactly $\operatorname{sp}_{p,2d}$ as defined
above. Apply \cite[Proposition~3.6.2, p.~148]{Verdier1976} to the
coherent sheaf $\mathcal O_{\mathcal W}$. Flatness over $\Delta$
makes its derived restriction to $W_s$ equal to
$\mathcal O_{W_s}$. Verdier's proposition gives
\[
  \operatorname{sp}_{p,2d}[W_t,\mathcal O_{W_t}]
  =[W_0,\mathcal O_{W_0}].
\]
By \cite[(3.4.1), Theorem~3.4.6 and (3.4.7), pp.~136--137]{Verdier1976},
$[W_s,\mathcal O_{W_s}]$ is the homology class of the $d$-cycle
whose coefficient on each component is the generic length of
$\mathcal O_{W_s}$ along it. This gives Equation \eqref{eq:specialization-fundamental-class}. Hence, we are done.
\end{proof}

\subsection{Proof of the component specialization formula}
\label{app:component-proof}

\begin{proof}[Proof of Lemma~\ref{lem:component-specialization}]
The case $k=0$ is obvious. Suppose $k\geq1$. Let
\[
  \mathcal C_e\longrightarrow\Delta,
  \qquad
  \mathcal F_e\longrightarrow\Delta
\]
be the pulled back universal curve family and the pullback of the $f_{n+k,n}$ over the chosen smoothing disk (see Remark \ref{rem:one-node-cosp}). Similarly to the first paragraph of the proof of Lemma \ref{eq:top-cohomology}, there is a morphism
\[
  \rho_e:\mathcal F_e\longrightarrow
  \mathcal C_e^{(k)}
  :=\underbrace{\mathcal C_e\times_\Delta\cdots
      \times_\Delta\mathcal C_e}_{k\text{ factors}}.
\]
By Lemma~\ref{lem:component-colorings}, its fiber maps induce
isomorphisms on top Borel--Moore homology and satisfy
\[
  (\rho_{e,t})_*[Z_a(t)]
  =
  [C_{a(1)}(t)\times\cdots\times C_{a(k)}(t)],
\]
with the analogous formula at $t=0$.

We construct component families in $\mathcal C_e$.
Normalizing the total space, we have
\[
  \nu:\widetilde{\mathcal C}_e\longrightarrow\mathcal{C}_e.
\]
The local equations of $\mathcal{C}_e$ are $\{xy=0\}\subset \mathbb{A}^3_{x,y,t}$ at the persisting nodes and
$\{xy=t\}\subset \mathbb{A}^3_{x,y,t}$ at the node being smoothed, where in both cases $t$ is the variable on $\Delta$. Thus normalization separates
the persisting node branches, while being an isomorphism analytically locally around the smoothed node of the special fiber. So, the special fiber of
$\widetilde{\mathcal C}_e\to\Delta$ consequently has connected
components $K_v$ indexed by $v\in V(\Gamma/e)$. Further,
\[
  \nu(K_v)=\bigcup_{q_e(b)=v}C_b.
\]

After shrinking $\Delta$, these components extend to an
open-and-closed decomposition
\[
  \widetilde{\mathcal C}_e=\coprod_{v\in V(\Gamma/e)} T_v.
\]
Note,
\[
  [(\nu(T_v))_0]
  =
  \sum_{q_e(b)=v}[C_b].
\]

Now fix a map $a:\{1,\cdots, k\}\to V(\Gamma/e)$ and consider the proper flat family
\[
  \mathcal D_a
  :=
  \mathcal C_{a(1)}\times_\Delta\cdots
  \times_\Delta\mathcal C_{a(k)}
  \subset\mathcal C_e^{(k)}.
\]
The fibers are reduced. The central fiber components are precisely
\[
  \{C_b:=C_{b(1)}\times\cdots\times C_{b(k)} \mid \, b\in V(\Gamma)^k, \, q_e (b)=a\}.
\]

By Lemma~\ref{lem:specialization-duality},
\[
  \operatorname{sp}^{\mathcal C^{(k)}}_{e,*}
  [C_{a(1)}(t)\times\cdots\times C_{a(k)}(t)]
  =
  \sum_{q_e\circ b=a}[C_b].
\]

Compatibility with proper pushforward, by the same
lemma, gives the commutative square
\[
\begin{tikzcd}[column sep=large]
 H^{\mathrm{BM}}_{2k}(F_k(C_t,P_t),\Q)
   \arrow[r,"\operatorname{sp}_{e,*}"]
   \arrow[d,"(\rho_{e,t})_*"',"\sim"]
 &
 H^{\mathrm{BM}}_{2k}(F_k(C,P),\Q)
   \arrow[d,"(\rho_{e,0})_*","\sim"']
 \\
 H^{\mathrm{BM}}_{2k}(C_t^k,\Q)
   \arrow[r,"\operatorname{sp}^{\mathcal C^{(k)}}_{e,*}"']
 &
 H^{\mathrm{BM}}_{2k}(C^k,\Q).
\end{tikzcd}
\]
As we just calculated the lower horizontal map, we showed \eqref{eq:component-specialization}. It also readily follows that $\operatorname{sp}_{e,*}=i_e^{\otimes k}$. By Equation \eqref{eq:specialization-adjointness}, cohomological cospecialization is its dual; since $i_e^\vee=r_e$, it equals $r_e^{\otimes k}$. Hence, the proof is complete.
\end{proof}
\section{The graph strata of a forgetful fiber}
\label{app:labelled-fiber}

\begin{lem}\label{lem:forgetful-fiber-strata}
Let $(C,P)$ be a stable pointed curve whose irreducible components have
rational normalization. The geometric fiber $F_k(C,P)$ admits a finite
stratification by the dual graph of the source curve. Each stratum is a
finite quotient of a disjoint union of products of configuration spaces
on punctured projective lines and spaces $\mathcal M_{0,s}$.
In particular, $H^j(F_k(C,P),\mathbb Q)$ is mixed Tate for every $j$.
\end{lem}

\begin{proof}
Write $\Gamma$ for the dual graph of $(C,P)$. A $\C$-point of $F_k(C,P)$ is a marked curve $(C',P')$ together with an identification of its
stabilization, after forgetting the last $k$ markings, with $(C,P)$. Stratify $F_k(C,P)$ by stable graph type. We are also fixing $\beta: st(\Gamma')\xrightarrow{\simeq} \Gamma$. Denote the resulting locus by $Y_{\Gamma'}$. Note that this is an irreducible component of $\cS_{\Gamma'}\cap F_k(C,P)$ (as the latter does not remember $\beta$).

For each $v\in V(\Gamma)$, let $\widetilde C_v$ be the normalization of $C_v$. Let $D_v\subset\widetilde C_v$ consist of the
markings from $P$ that are in $C_v$ and together with the preimages of the nodes of $C$ along $C_v$. Set $U_v=\widetilde C_v\setminus D_v$. To describe the locus $Y_{\Gamma'}$, we have to describe the remaining marked points on $\widetilde C_v$ and also the attachments of contracted tails over smooth points of $U_v$.
Set $I_{v,\Gamma'}$ to be the indexing set for the labels of the points mentioned above. Their positions are precisely parametrized by
$\operatorname{Conf}_{I_{v,\Gamma'}}(U_v)$. Note, each contracted tail contributes one attachment point, regardless of how many markings it carries.

Let $W_{\Gamma'}$ index the contracted components (these are vertices) of $\Gamma'$ under stabilization to $\Gamma$. Each $w\in W_{\Gamma'}$ has $g(w)=0$ and has at least a total of $3$ markings and nodes; let $s_w$ be the total number of markings and node
branches on the component corresponding to $w\in \Gamma'$. The choices of the markings give $\mathcal M_{0,s_w}$. Now we claim that
\begin{equation}\label{product-formula}
  Y_{\Gamma'} \simeq
  \prod_{v\in V(\Gamma)}
    \operatorname{Conf}_{I_{v,\Gamma'}}(U_v)
  \times
  \prod_{w\in W_{\Gamma'}}\mathcal M_{0,s_w}.
\end{equation}
We construct the isomorphism on families. Let $(X\to S,\iota)$ be an $S$-point of $Y_{\Gamma'}$, where
$\iota:\operatorname{st}(X)\xrightarrow{\sim}(C,P)\times S$
is the chosen identification after forgetting the last $k$ markings. Each vertex
$u\in V(\Gamma')$ determines a smooth curve $X_u\to S$ with a section
for each marking and each node corresponding to $u$. The family $X$
is obtained by gluing the two sections corresponding to each edge.

Fix $v\in V(\Gamma)$, and let $u_v\in V(\Gamma')$ be the vertex corresponding to the component that dominates the component corresponding to $v$. For each $d\in D_v$, write $s_{v,d}:S\to X_{u_v}$ for the
section corresponding under $\beta$ to the retained marking or node
branch at $d$. On the image $X_{u_v}\to X$, stabilization keeps precisely these
sections and discards the other sections. Since $|D_v|\geq 3$, the family $X_u/S$
is stable. So, we obtained an $S$-isomorphism of stable families
\[
  \iota_v:X_{u_v}\xrightarrow{\sim}\widetilde C_v\times S,
  \qquad
  \iota_v\circ s_{v,d}=(d,\operatorname{id}_S)
  \quad\text{for every }d\in D_v.
\] 
The rest of the markings that are forgotten and that live on $X_{u_v}$ and the nodes of $X_{u_v}$ together gives a morphism $S\to\operatorname{Conf}_{I_{v,\Gamma'}}(U_v)$. Similarly, at a vertex $w$ corresponding to a contracted component under the forgetful map, the family is a smooth rational curve over $S$ with $s_w$ labelled
sections, hence gives a morphism $S\to\mathcal M_{0,s_w}$.

Conversely, an $S$-point of the product gives $\widetilde C_v\times S$ with the sections, and this data is enough to glue them and give a map $S\to Y_{\Gamma'}$. So, we have proved the isomorphism in Equation \eqref{product-formula}.

Finally, it is well-known that each factor is affine and it is the complement of a hyperplane arrangement (see \cite[\S1, first few paragraphs]{Cohen2000} and \cite[\S2.1, Eqn. (2.3)]{Brown2009}). Their product is again an arrangement complement, so
$H^i(Y_{\Gamma'},\mathbb Q)$ has type $(i,i)$
\cite[p.~931]{Shapiro1993}. Poincar\'e duality shows that the
compactly supported cohomology for $Y_{\Gamma'}$ is mixed Tate.

Filter $F_k(C,P)$ by adding the loci $Y_{\Gamma'}$ successively. The localization exact sequences and closure of
mixed Tate structures under subquotients and extensions shows that
$H_c^j(F_k(C,P),\mathbb Q)$ is mixed Tate. Properness identifies this
group with $H^j(F_k(C,P),\mathbb Q)$.
\end{proof}

\section*{Acknowledgements}
The author thanks his advisor, Mircea Musta\c{t}\u{a}, for useful discussions and all the support provided. Also, the author thanks  Dan Petersen, Younghan Bae, and Sam Payne for helpful discussions about the geometry of the moduli spaces of curves. In particular, this work has been inspired by work of Dan Petersen. 

\section*{Declaration on AI use}
Chatgpt Pro was used. The author had the idea to use the previous paper \cite{ZDecomp-Theorem-for-curves} to bound the level from above (the "if" part of Theorem \ref{thm:main}) on which the $\cS_{\Gamma}$ appears as a stratum. The obstruction that shows that the $\cS_{\Gamma}$ occurs only if the inequality stated in the Theorem \ref{thm:main} is true was suggested by AI, and by further discussions, a correct proof was generated and the author corrected, cleaned, and modified the arguments to make them clearer and more meaningful.

\bibliographystyle{amsalpha}
\bibliography{genus_one_supports}

\end{document}